\documentclass{amsart}
\usepackage[a4paper, margin=1in]{geometry}
\usepackage[utf8]{inputenc}
\usepackage{amssymb,amsmath,amsthm}
\usepackage{tikz}
\usepackage{xcolor}
\usetikzlibrary{calc}
\usepackage{enumitem}
\usepackage{hyperref}
\theoremstyle{plain}
\usepackage{accents}

\newtheorem{thm}{Theorem}
\newtheorem{lem}[thm]{Lemma}
\newtheorem{prop}[thm]{Proposition}

\theoremstyle{definition}

\newtheorem{remark}[thm]{Remark}

\newcommand{\Norm}[1]{\left\|#1\right\|}

\newcommand{\R}{\mathbb{R}}
\newcommand{\Z}{\mathbb{Z}}
\newcommand{\N}{\mathbb{N}}
\newcommand{\Rn}{\R^n}
\newcommand{\sph}{\mathbb{S}^{n-1}}
\newcommand{\mm}{\mathcal{M}}
\newcommand{\supp}{\textrm{supp} \ }
\def\inn#1#2{\langle#1,#2\rangle}
\newcommand{\norm}[1]{\lVert #1 \rVert}

\newcommand{\eps}{\varepsilon}
\newcommand{\dt}{\ud t}
\newcommand{\ud}{\mathrm{d}}
\newcommand{\dw}{\mathrm{d}w}
\newcommand{\du}{\mathrm{d}u}

\newcommand{\grp}[1]{\mathfrak{g}_{#1}}
\newcommand{\bldr}{\boldsymbol{r}}
\newcommand{\bldt}{\boldsymbol{t}}

\title{Sharp $L^p$ bounds for $k$-parameter spherical maximal function}

\author[A. Govindan Sheri]{Aswin Govindan Sheri}
\address[A. Govindan Sheri]{Azim Premji University, Bhopal}
\email{aswin.gs@apu.edu.in}

\author[K. Jotsaroop]{K. Jotsaroop}
\address[K. Jotsaroop]{Department of Mathematical Sciences, Indian Institute of Science Education and Research Mohali, Mohali--140306, Punjab, India.}
\email{jotsaroop@iisermohali.ac.in}

\author[J. Singh]{Joydwip Singh}
\address[J. Singh]{Department of Mathematical Sciences, Indian Institute of Science Education and Research Mohali, Mohali--140306, Punjab, India.}
\email{joydwipsingh@gmail.com, joydwipsingh@iisermohali.ac.in}



\begin{document}
\begin{abstract}
  Define the $k$-parameter $(1\leq k \leq n)$ spherical maximal function on $\mathbb{R}^n$ by
  $$\mathcal{M}_{k,n}f(x)=\sup_{\bldr\in(0,\infty)^k}|f\ast\sigma_{\bldr}(x)|,$$
  using the anisotropic dilation
$\delta_{\bldr}(u_1,\dots, u_n) =  (r_1u_1,\dots,r_{k-1}u_{k-1},r_ku_k,\dots,r_k u_n).$ We establish sharp $L^p$ estimates for $f\rightarrow \mathcal{M}_{k,n}f$ which include the strong spherical maximal function for $k=n$ and the Stein spherical maximal function for $k=1$. The proof is based on a $TT^*$ argument presented in \cite{chen_strong_max} suitably modified to the $k$-parameter setting. We also construct a sharp example for the necessity of the range of $p$ for the $L^p$ boundedness of $\mathcal{M}_{k,n}$. 
\end{abstract}
\maketitle
\section{Introduction}
Fix integers $1\le k\le n$. Let $\bldr =(r_1,\dots,r_{k})$ where $r_i\in(0,\infty)$ for all $i=1, \ldots, k$, consider the anisotropic dilation
\[
\delta_{\bldr}(u_1,\dots, u_n) :=  (r_1u_1,\dots,r_{k-1}u_{k-1},r_ku_k,\dots,r_k u_n).
\]
Let $\sigma$ denote the normalized spherical measure on $\sph$ and its $\bldr$-dilate $\sigma_{\bldr}$ defined by the action
\[ \langle \sigma_{\bldr} , f\rangle := \langle \sigma, f \circ \delta_{\bldr} \rangle.\]
Let us define the $k$-parameter spherical maximal function on $\mathbb{R}^n$ by
\begin{equation*} 
\mathcal{M}_{k,n}f(x)=\sup_{\bldr\in(0,\infty)^k}|f\ast\sigma_{\bldr}(x)| .
\end{equation*}
$\mathcal{M}_{k,n}f$ defined above is a generalization of Stein's spherical maximal function. In this paper, we are interested in studying the sharp $L^p$ mapping properties of the map $f\rightarrow\mathcal{M}_{k,n}f$. 
We obtain the following sharp $L^p$ bounds for the $k$-parameter spherical maximal function.

\begin{thm}\label{thm: main} Let $2n - k > 3$.
   $\mathcal{M}_{k,n}$ is bounded on $L^p(\mathbb{R}^n)$ if and only if $p > p_{k,n}$, where $p_{k,n} = \frac{2n-k+1}{2n-k-1}$.
\end{thm}
In particular, if we take $k=1$ and $k=n$, we recover Stein's spherical maximal theorem \cite{stein_spherical_max} for $n \geq 3$ and the sharp $L^p$ estimates for the strong spherical maximal function \cite{chen_strong_max} for $n \geq 4$ respectively. 

Since $\mm_{k,n}$ is dominated by $\mm_{n,n}$, the strong spherical maximal theorem from \cite{chen_strong_max} shows that $\mathcal{M}_{k,n}$ is bounded on $L^p(\R^n)$ for $p > \frac{n+1}{n-1}$. Prior to their result, $\mathcal{M}_{k,n}$ with $k < n$ is known to be bounded on $L^p(\R^n)$ when $p > 2$ for all $n \geq 3$ (See \cite[\S 3]{Lee_Lee_Oh_Strong_Higher_PAMS_2025}). Theorem~\ref{thm: main} improves upon these results and together with \cite{bourgain_circular}, \cite{chen-et-al-strongsph} and \cite{hickmanZahl_strongsph} (for $\mm_{1,2}, \mm_{2,2}, \mm_{3,3}$ respectively), it completely resolves the problem of $L^p$ boundedness for $\mm_{k,n}$.

\vspace{2mm}
The study of $L^p$ mapping properties of maximal functions is an important tool in classical harmonic analysis for proving pointwise a.e. convergence. The boundedness of Stein's spherical maximal function on $L^p$ is connected to the a.e. convergence of the solution of wave equation to the initial data if it lies in the same $L^p$ space. In \cite{stein_spherical_max},  Stein established that $\mathcal{M}_{1,n}$ is bounded on $L^p(\mathbb R^n)$ for $n\geq 3$ if and only if  $p>n/(n-1)$. Bourgain extended this result to dimension two in \cite{bourgain_circular} by combining geometric and Fourier analytic arguments.

In the last few years the multi-parameter analogue of Stein's spherical maximal function has garnered a lot of attention. The multi-parameter analogue $\mathcal{M}_{n,n}$, also known as the strong spherical maximal function, involves the averages over a family of axis-parallel ellipsoids. Since the length of each of the principal axes varies independently, the range of admissible $p$ for $\mathcal{M}_{n,n}$ is strictly smaller compared to $\mathcal{M}_{1,n}$. Specifically, \cite{hickmanZahl_strongsph} conjectured the sharp range to be $p>\frac{n+1}{n-1}$. In \cite{Leeoh}, Lee-Lee-Oh proved the $L^p$ boundedness of $\mathcal{M}_{n,n}$ for $n = 2$ in the partial range $p>4$. In \cite{Leeoh} they also considered  maximal averages over ellipsoids with axes varying over all directions. Their proof is based on a multi-parameter version of local smoothing estimates and decoupling inequalities. The optimal range $p>3$ for $\mathcal{M}_{n,n}$ when $n=2$ was obtained by Chen-Guo-Yang \cite{chen-et-al-strongsph}. In \cite{chen-et-al-strongsph}, the authors generalized the notion of cinematic curvature for a $d$-dimensional family of curves in $\R^2$ and proved $L^p$ estimates for the maximal function corresponding to the family of curves in $\R^2$ satisfying a $d$-parameter cinematic curvature condition. They further deduce the optimal estimates for $\mathcal{M}_{2,2}$ as a special case of Theorem $1.1$ in \cite{chen-et-al-strongsph}. While for $n \geq 3$, the boundedness of $\mathcal{M}_{n,n}$ was established by Lee-Lee-Oh \cite{Lee_Lee_Oh_Strong_Higher_PAMS_2025} for the range $p>\frac{2(n+1)}{n-1}$.  Later Hickman-Zahl \cite{hickmanZahl_strongsph} improved this range to $p>2$ for all $n\geq 3$, which also established sharp estimates when $n=3$. One of the key arguments in \cite{hickmanZahl_strongsph} is proving $L^2$ bounds for the discretized version of $\mathcal{M}_{n,n}$, which, through a duality argument, reduces to estimating the sum over the volume of the intersection of all pairs of $\delta$ inflated axis-parallel ellipsoids varying over a given discrete collection. Very recently, sharp $L^p$ estimates for $\mathcal{M}_{n,n}$ for all $n \geq 3$ were established by Chen \cite{chen_strong_max} and Lee-Lee-Oh \cite{Lee_Lee_Oh_Lr_spherical_Maximal_2026} independently. For more results in the multi-parameter setting the reader is referred to \cite{Erdogan, Cho, Zahl, LEESJ} and the references therein.

\medskip
Our proof of the sufficiency part in Theorem~\ref{thm: main} is based on a $TT^*$ argument presented in \cite{chen_strong_max}. First, we restrict the radial parameters to a unit scale and consider the local variant of the maximal function. It is then split into dyadic pieces by splitting the surface measure $\sigma$ into oscillatory terms. The question then reduces to establishing a decay in the $L^p$ operator norm of each of these pieces. Since $p_{k,n} < 2$ when $2n - k > 3$, we can obtain the required $L^p$ bounds by interpolating a trivial $L^q$ estimate and a sharp $L^2$ estimate, with the latter being a crucial step in the analysis. After linearizing the maximal function, we apply $TT^*$ and seek pointwise bounds for the kernel of the associated oscillatory integral operator. The kernel is an oscillatory integral with a quadratic phase function. At this point, our argument deviates from \cite{chen_strong_max} in two key respects:
\begin{itemize}
    \item In \cite{chen_strong_max}, the author was able to efficiently estimate the kernel by using van der Corput lemma and a non-stationary phase argument. In our case, the phase function is simpler as there are only $k$ independent radial coordinates. Because of this, we manage to get additional decay from some of the oscillatory integrals in the kernel.
    \item In \cite{chen_strong_max}, in order to estimate the kernel, the author had to assume that one of the coordinate-wise integration happens away from the origin. Since each radial parameter acts independently for the strong maximal function, there is symmetry in the estimation of the kernel with respect to any of these coordinates. In our analysis, however, the symmetry breaks, and we have a group of \textit{block} variables, which corresponds to the radial parameters that change together, and a group of \textit{free} variables, which corresponds to the $(k-1)$ radial parameters that change independently of each other. See Section~\ref{sec: proof of main prop} for more details. The estimation of the kernel must be sensitive to the size of the block in the range of integration, and so, we have to further decompose the kernel. Once the decomposition is carried out, integration-by-parts and small support considerations allow us to appropriately estimate each of the pieces. 
\end{itemize} 
Both aspects are reflected in the Block lemma (Lemma \ref{lem:block}) and this is the key result that allows us to improve upon \cite{chen_strong_max}.

The passage from local to global radii is standard, but the available argument
in~\cite{chen_strong_max} is for independent dilations in every coordinate. Since our dilations are grouped, we include a self-contained proof in this generality
(Proposition~\ref{prop: local_to_global}); it may also be useful for other maximal functions
with grouped dilations.

At the core of the proof lie some fairly standard techniques to estimate oscillatory integrals. While it is useful to have such an argument that can be applied for a broad class of maximal functions, we are curious to know if these maximal estimates can also be established by arguments of geometric flavour (see \cite{hickmanZahl_strongsph, hickman2024spherical} or \cite{Schlag1998}, for example). The authors' interest in the problem originally arose out of such techniques, and to the best of our knowledge, no one has attempted to find geometric arguments to estimate $\mm_{k,n}$ when $1 < k < n$.

The construction of the sharp example in Section~\ref{sec: sharp example} is a generalization of the argument by Hickman-Zahl in \cite{hickmanZahl_strongsph}. The construction can be motivated by a simple parameter-counting heuristic. The maximal function $\mathcal{M}_{k,n}$ takes the supremum over a $k$-parameter family of radii. For a generic $x \in \Rn$, fixing one radial parameter, an ellipsoid can be found centered at $x$, passing through the origin. Furthermore, for a fixed $(k-1)$-dimensional subspace $\mathcal{W}$, the remaining $(k-1)$ radial parameters can be chosen so that the ellipsoid is tangential to $\mathcal{W}$ at the origin. This will result in large overlap between such an ellipsoid and a neighbourhood of $\mathcal{W}$. In particular, for a rectangle $R_{\delta}$ centered at the origin with $\delta^{1/2}$ as the diameter of $\mathrm{proj}_{\mathcal{W}}(R_{\delta})$ and $\delta$ as the diameter of $\mathrm{proj}_{\mathcal{W}^{\perp}}(R_{\delta})$, we can show that $\mm_{k,n} {\chi_{R_{\delta}}}(x) \gtrsim \delta^{\frac{k-1}{2} + (n-k)}$. Since $|R_{\delta}| \sim \delta^{\frac{k-1}{2} + (n-k + 1)}$ and $x$ is generic, this forces the necessary range of boundedness to be $p \geq p_{k,n}$. The end-point can be removed by choosing the test function more carefully. See Section~\ref{sec: sharp example} for further details.

\medskip  
{\bf{Plan of the paper:}} The paper is organised as follows. In Section~\ref{sec: freq localis} we present the proof of Theorem~\ref{thm: main}, laying out the main propositions and lemmas. In Section~\ref{sec: proof of main prop} we prove $L^2$ decay estimate of the corresponding local maximal function. Section~\ref{sec: block lemma} is devoted to proving an important result for the block coordinates, Lemma~\ref{lem:block}. The sharp example to prove the necessity part of Theorem~\ref{thm: main} is given in Section~\ref{sec: sharp example}. Finally, in Section~\ref{Section: Local to global} we show how one can obtain the required estimate for the global maximal function from the corresponding local maximal function.

{\bf{Notations:}} Throughout the paper we use standard notations. For two non-negative numbers $N_1$ and $N_2$, by the expression $N_1\lesssim N_2$, we mean that there exists a constant $C>0$ such that $N_1\leq C N_2$. We write $N_1\sim N_2$, when both $N_1\lesssim N_2$ and $N_2\lesssim N_1$ hold. Whenever the implicit constant depends on $\epsilon$, we write $N_1\lesssim_{\epsilon}N_2$ or $N_1\sim_{\epsilon} N_2$. For a measurable set $E \subseteq \mathbb{R}^n$, we denote $|E|$ to be the Lebesgue measure of the set. By $\mathbf{1}_{E}$ we denote the characteristic function of the set $E$. For $x\in\R^n$, $|x|$ denotes the standard Euclidean norm. For $t >0$, $\log t$ denotes the logarithm of $t$ with base $2$.

\section{Proof of the sufficiency part in Theorem~\ref{thm: main}}\label{sec: freq localis}
In this section we prove Theorem~\ref{thm: main}. As done in \cite[\S 6]{chen_strong_max}, we write the surface measure on the sphere as a constant multiple of the delta distribution for the function $|u|^2-1$. More precisely, we use the identity $\sigma = c_n \delta(|u|^2 - 1)$, where $\delta$ is the Dirac-delta and $c_n$ is a dimensional constant. Here, the identity is in the sense of distributions.

Using the Fourier transform of the delta distribution, we can further decompose the measure into a dyadic sum of smooth kernels. 
Choose $\beta, \widetilde{\beta} \in C_{c}^{\infty}(\R)$ with $\supp \beta \subseteq \{\tau: 1/2 < |\tau| < 2 \}$ and $\supp \widetilde{\beta} \subseteq [-2,2]$ such that
\[ \widetilde{\beta}(\tau) + \sum_{\lambda \in 2^{\N}} \beta(\tau/\lambda) = 1 \qquad \text{ for any} \quad \tau \in \R.\]
Let $\chi \in C_{c}^{\infty}(\R^n)$ be chosen with $\supp \chi \subseteq \{u \in \Rn : 1/2 < |u| < 2 \}$ and $\chi \equiv 1$ near $\mathbb{S}^{n-1}$. For $\lambda \in 2^{\N} \cup \{1 \}$, define the kernel $K_{\lambda}(u)$ to be $ \chi(u) \check{\tilde{\beta}}(|u|^2 - 1)$ when $\lambda = 1$, and
\begin{align*}
    K_{\lambda}(u) := \lambda \chi(u)\check{\beta}(\lambda(|u|^2 - 1)), \qquad \lambda \in 2^{\N}.
\end{align*}
In view of the distributional identity, we obtain \begin{equation}\label{eq: sigma_dyad_sum}
    \sigma = c_n (K_1 + \sum_{\lambda \in 2^{\N}} K_{\lambda}),
\end{equation} where the sum converges in the sense of distributions.
For $d=n-k+1$, $\bldr= (r_1,\dots,r_{k-1},\rho)$ and $\lambda \in 2^{\N} \cup \{1 \}$, define
\begin{equation*} 
K_{\lambda,\bldr}(u) : =\frac{1}{r_1\cdots r_{k-1}\,\rho^{d}}\,K_{\lambda}(\delta_{\bldr}^{-1}u).
\end{equation*}
Consider the frequency localised maximal function
\begin{equation*} 
    M_{\lambda}f(x) := \sup_{\bldr \in (0,\infty)^{k}}|K_{\lambda,\bldr} \ast f(x)|.
\end{equation*}
By \eqref{eq: sigma_dyad_sum} and triangle inequality,
\[\|\mathcal{M}_{k,n}\|_{L^p(\Rn) \to L^p(\Rn)} \leq c_n\sum_{\lambda \in 2^{\N} \cup \{1 \}} \|M_{\lambda} \|_{{L^p(\Rn) \to L^p(\Rn)}}. \]
Since $|K_{\lambda}(u)| \lesssim_n \lambda \mathbf{1}_{[-2,2]^n}$, iterated applications of the one-dimensional Hardy-Littlewood maximal theorem give
\begin{equation}\label{eq: max_trivial_bd}
   \norm{M_{\lambda}}_{L^q(\Rn) \rightarrow L^q(\Rn)} \lesssim_n \lambda \qquad \text{ for any} \quad 1 < q \leq \infty. 
\end{equation}
This can be used to estimate $M_{\lambda}$ with $\lambda = 1$. To prove that $\mathcal{M}_{k,n}$ is bounded on $L^p(\Rn)$, it remains to show there exists $\eps > 0$ such that
\begin{equation}\label{eq: max_lp_decay}
    \norm{M_{\lambda}}_{L^p(\Rn) \rightarrow L^p(\Rn)} \lesssim \lambda^{-\eps} \qquad \text{ for all} \quad \lambda \in 2^{\N}.
\end{equation}
Note that when $p = \infty$, we have the trivial estimate
\begin{equation}\label{eq: l_infty_bd}
    \norm{M_{\lambda}}_{L^{\infty}(\Rn) \rightarrow L^{\infty}(\Rn)} \lesssim 1 \qquad \text{ for all} \quad \lambda \in 2^{\N},
\end{equation}
as $K_{\lambda}$ is uniformly bounded in $L^1$. For $p > p_{k,n}$, the decay estimate \eqref{eq: max_lp_decay} now follows if for any $\varrho > 0$, there exists $C_{\varrho} > 0$ such that
\begin{equation}\label{eq:l2 decay}
	\norm{M_{\lambda}}_{L^2(\Rn) \rightarrow L^2(\Rn)} \lesssim C_{\varrho}\lambda^{-(\frac{(2n -k -3)}{4} - \varrho)} \qquad \text{for all} \quad \lambda \in 2^{\N}.
\end{equation}
Indeed, when $p > 2$, we just have to interpolate the nontrivial decay in \eqref{eq:l2 decay} with the uniform bound in \eqref{eq: l_infty_bd} (note that $2n - k -3 > 0$ by assumption). On the other hand, if we interpolate \eqref{eq:l2 decay} with the linear growth in \eqref{eq: max_trivial_bd} for choices of $q$ arbitrarily close to $1$, \eqref{eq: max_lp_decay} can be achieved with $\eps = \eps(p)$ in the range $p_{k,n}<p<2$. Thus, to prove the sufficiency part in the main theorem, we only have to establish the decay in \eqref{eq:l2 decay} for the frequency localized maximal functions.

\subsection{\texorpdfstring{$L^2$}{} estimate for \texorpdfstring{$M_{\lambda}$}{}}
We are able to deduce the key decay estimates for the $L^2$ operator norm of $M_{\lambda}$ with a log loss in $\lambda$.
\begin{prop}\label{prop: sharp L2 decay}
      Let $\alpha(n,k) :=(2n -k -3)/4$. There exists $\mu > 0$ such that for $\lambda \geq 2$, we have
    \begin{equation*}
\norm{M_{\lambda}}_{L^2(\Rn) \rightarrow L^2(\Rn)} \lesssim_n (\log(\lambda))^\mu \lambda^{-\alpha(n,k)}.
\end{equation*}
\end{prop}
In order to prove Proposition~\ref{prop: sharp L2 decay} we reduce the $L^2$ estimates of the (global) maximal function to that of its local variant. Define
\begin{equation*}
    M_{\lambda}^{\textrm{loc}}f(x) := \sup_{\bldr \in [1,2]^{k}}|K_{\lambda,\bldr} \ast f(x)| ,
\end{equation*} where we have localised the radii to scale one.
\begin{lem}\label{lem: loc_to_glob}
Suppose that the local maximal operator satisfies
\begin{equation*}
\Norm{ M_{\lambda}^{\textrm{loc}}}_{L^2(\R^n) \rightarrow L^2(\R^n)} \leq A.
\end{equation*}
Then, there exists $C$ (depending on $n,k$) such that
\begin{equation*}
\Norm{M_{\lambda}}_{L^2(\R^n) \rightarrow L^2(\R^n)}
\leq C ((\log n + M)^{k/2}A + 2^{-M}\lambda^2)  \qquad \text{for} \quad M \geq 3.
\end{equation*}
\end{lem}
The proof of a more general version of the above lemma is provided in Section~\ref{Section: Local to global}. In view of the lemma, it suffices to obtain good bounds for the local maximal function.
\begin{prop}\label{prop: sharp L2 decay_local}
For $\lambda \geq 2$, we have
    \begin{equation*}
    \norm{M_{\lambda}^{\textrm{loc}}}_{L^2(\Rn) \rightarrow L^2(\Rn)} \lesssim_n \log(\lambda)\, \lambda^{-\alpha(n,k)}.
\end{equation*}
\end{prop}
By combining Proposition~\ref{prop: sharp L2 decay_local} with Lemma~\ref{lem: loc_to_glob} after fixing $M = \lceil(\alpha(n,k) + 2)\log \lambda \rceil$, we deduce the global maximal estimate in Proposition~\ref{prop: sharp L2 decay} with $\mu = (k+2)/2$.

\section{Proof of Proposition~\ref{prop: sharp L2 decay_local}}\label{sec: proof of main prop}

\subsection*{Standard reductions}
Fix $\lambda \geq 2$ and $2 \leq k \leq n-1$ (See Remark~\ref{rem: endpoints} for the extreme cases). It suffices to prove the bound for a linearization $Lf(x):=K_{\lambda,\bldr(x)}*f(x)$ with $\bldr(x)=(r'(x),\rho(x))$ measurable and $[1,2]^k$-valued, with constants independent of the choice of $\bldr(x)$. By Fourier inversion formula,
\begin{align}\label{eq: FIO_freq_loc}
    Lf(x)= \int_{\mathbb{R}^n} \int_{\mathbb{R}} \beta(\tau/\lambda)\,e^{2\pi i\tau F_x(y)}\,a_x[\chi](y)\,f(y)\,d\tau\,dy,
\end{align}
where 
\[
F_x(y) : =\sum_{i = 1}^{k-1} b_i(x)(y_i-x_i)^2+b(x)\sum_{i = k}^n (y_i-x_i)^2-1,\quad b_i=r_i^{-2},\quad b=\rho^{-2},
\]
and 
\[
a_x[\chi](y)=\frac{\chi\big(\delta_{r(x)}^{-1}(x-y)\big)}{r_1(x)\cdots r_{k-1}(x)\rho(x)^{d}}.
\]
Let $$K(x,y)=\int_{\mathbb{R}} \beta(\tau/\lambda)\,e^{2\pi i\tau F_x(y)}\,a_x[\chi](y) \, d\tau. $$ Note that $Lf(x)=\int K(x,y)f(y) \, dy$. The function $\beta(\tau/\lambda)$ is localised in $\tau$ to the scale $\lambda$. The goal is to capture the decay of the kernel $K$ by using the oscillation in the integral expression of $K$. To do that more effectively in our case, we decompose the kernel $K$ further with respect to the last $d=n-k+1$ variables at the scale of $\sqrt{\lambda}$. Note that $\sqrt{\lambda}$ is a natural scale of decomposition of $\chi$ in the last $d$ variables due to appearance of the terms like $\tau b(x)\sum_{i = k}^n (y_i-x_i)^2$ in the corresponding phase function $e^{2\pi i\tau F_x(y)}$ for the kernel $K$.

Fix $\psi\in C_c^\infty(1/2,2)$ with $\sum_{j\in\mathbb Z}\psi(2^{-j}s)=1$ for $s>0$, and put $\theta_j=2^j\lambda^{-1/2}$. Fix also a smooth partition of unity $\zeta_1+\dots+\zeta_d=1$ on $\mathbb{S}^{d -1}$ with $\supp\zeta_m\subset\{|\omega_m|> 1/(2\sqrt d)\}$. Let $J=\lceil\log_2(4\lambda^{1/2})\rceil$. Writing $u=(u',u'')\in\R^{k-1}\times\R^{d}$, $u'$ will be henceforth referred as the \emph{free} coordinates and $u''=(u_k,\dots,u_n)$ as the \emph{block}. 
Since $\chi$ is supported inside $B(0,2)$, we can write
\[
\chi=\chi_0+\sum_{j=1}^J\sum_{m=1}^{d}\chi_{j,m},
\]
where
\[
\chi_{j,m}(u)=\chi(u)\,\psi\big(|u''|/\theta_j\big)\,\zeta_m(u''/|u''|),\qquad
\chi_0(u)=\chi(u)\Big(1-\sum_{j\ge1}\psi(|u''|/\theta_j)\Big).
\]
Note that 
\begin{align*}
   \supp\chi_0 & \subseteq \{|u''|\le2\lambda^{-1/2}\} \qquad \text{and}\\ \supp\chi_{j,m} & \subseteq \{\theta_j/2<|u''|<2\theta_j,\ |u_m|>|u''|/(2\sqrt d)\} \qquad \text{ for all }j \leq J. 
\end{align*}

Write $L_0$, $L_{j,m}$ for the corresponding operators where $\chi$ in \eqref{eq: FIO_freq_loc} is replaced by $\chi_0$ and $\chi_{j,m}$ respectively. The sum over $(j,m)$ has $O(\log\lambda)$ terms, so by the triangle inequality, it suffices to prove
\begin{equation}\label{eq:fio_op_est}
\|L_0\|_{L^2(\Rn)\to L^2(\Rn)}+\|L_{j,m}\|_{L^2(\Rn)\to L^2(\Rn)}\ \lesssim\ \lambda^{-\alpha(n,k)}\qquad\text{uniformly in} \quad j,m .
\end{equation}
Following \cite{chen_strong_max}, the broad strategy to obtain these bounds is through the $TT^*$ argument. From \eqref{eq: FIO_freq_loc}, we see that the kernel of either $L_0L_0^*$ or $L_{j,m}L_{j,m}^*$ is of the form
\begin{align}\label{eq: kernal_dual}
\mathcal K[w](x,z)= \int_{\mathbb{R}} \int_{\mathbb{R}} \beta(\tau / \lambda)\overline{\beta(\sigma / \lambda)}\,e^{-2\pi i(\tau-\sigma)}\int_{\mathbb{R}^n} e^{2\pi i(P_{\rm free}(y')+P_{\rm blk}(y''))}\,w(y)\,dy\,d\tau\,d\sigma,    
\end{align}
with an amplitude function $w$ that depends on the operator and the phase which contains 
\[P_{\rm free}(y')=\sum_{i<k} \tau b_i(x)(y_i-x_i)^2-\sigma b_i(z)(y_i-z_i)^2 \qquad \text{and} \qquad P_{\rm blk}(y'')=\sum_{i= k}^n \tau b(x)(y_i-x_i)^2 - \sigma b(z)(y_i-z_i)^2. \]
The goal is to obtain the estimates
\begin{align}\label{eq: kernel_est}
    \sup_{x \in \Rn} \int_{\mathbb{R}^n} |\mathcal{K}[w](x,z)| \, dz + \sup_{z \in \Rn} \int_{\mathbb{R}^n} |\mathcal{K}[w](x,z)| \, dx \lesssim \lambda^{- 2\alpha(n,k)},
\end{align}
which implies \eqref{eq:fio_op_est} by Schur's test. 

The estimation of the kernel is carried out through two different arguments for the different operator parts:
\begin{itemize}
    \item For $L_0$, the degenerate part, the block integral in the expression \eqref{eq: kernal_dual} does not offer any oscillations, so we estimate these integrals trivially, using the restrictions on the range of integration.
    \item For the parts $L_{j,m}$, however, non-stationary phase arguments can be used along with the small support conditions for the estimation. We also need to freeze one of block variables in order to get the sharp decay in $\lambda$. 
\end{itemize}

Before we deal with the oscillatory integrals of the kernel of the form $\mathcal K[w](x,z)$ as mentioned above, we state two important lemmas. We will use these lemmas crucially in proving the main estimates for $\mathcal K[w](x,z)$.
\begin{lem}[Lemma~3.1 of \cite{chen_strong_max}]\label{lem:free}
Let $m\ge1$, $R\ge1$, $\lambda\ge1$, $c_0\lambda\le|\tau|\le C_0\lambda$, $|\sigma|\le C_0\lambda$, $b_-\le b_i,c_i\le b_+$, and
\[P(u)=\sum_{i=1}^m[\tau b_i(u_i-x_i)^2-\sigma c_i(u_i-z_i)^2].\] 
If $a\in C_c^m(\R^m)$ is supported in $z+[-R,R]^m$, then
\[
\Big|\int_{\mathbb{R}^m} e^{2\pi iP(u)}a(u)\,\du\Big|\lesssim\|\partial_1\cdots\partial_ma\|_{L^1}\prod_{i=1}^m(1+\lambda|x_i-z_i|)^{-1/2}.
\]
\end{lem}

\begin{lem}[Block lemma at scale $\theta$]\label{lem:block}
Let $e\ge1$, $C_1\ge1$, $0<\theta\le 8$, $\lambda\ge1$, and let $L\ge2$ be an integer. Let
\[
\eta=\tau b-\sigma c,\qquad v=x-z\in\R^e,\qquad V=\theta\lambda\,\norm{v}_\infty,
\]
\[
Q(w)=\sum_{i=1}^e\Big[\tau b\,(w_i-x_i)^2-\sigma c\,(w_i-z_i)^2\Big].
\]
Let $\lambda/2\le|\tau|\le2\lambda$, $|\sigma|\le2\lambda$, $b,c\in[1/4,1]$. Suppose $a\in C_c^{\infty}(\R^e)$ is supported in $z+[-C_1\theta,C_1\theta]^e$ and
\begin{equation}\label{eq:ampL}
|\partial^\alpha a(w)|\le A\,\theta^{-|\alpha|}\,(1+\theta^2|\eta|)^{-L}, \qquad \text{ for $w \in \R^e$ and any multi-index $\alpha.$}
\end{equation}
Then,
\[
\Big|\int_{\R^e} e^{2\pi iQ(w)}a(w)\,\dw\Big|\ \lesssim_{C_1,L,e}\ A\,\theta^{e}\,(1+\theta^2|\eta|)^{-2}\,(1+V)^{-(L-2)} .
\]
\end{lem}
We will prove Lemma~\ref{lem:block} in Section~\ref{sec: block lemma}.
 
\subsection*{Dealing with the degenerate part}
This is the part of the operator where we do not gain much from the oscillations in the block integral. Instead, we use only the restriction on the range of integration. The kernel of $L_0 L_0^*$ is $K[w_0](x,z)$ with $w_0 = a_x[\chi_0]\overline{a_z[\chi_0]}$. Note that $|\partial_{y'}^{\alpha}w_0(y',y'')|\lesssim_{\alpha} 1$ for any $\alpha \in \N_0^{k-1}$ and 
\[ |y'' - x''|, \  |y'' - z''| \leq 4\lambda^{-1/2}, \qquad |y' - x'|, \  |y' - z'| \leq 4 \qquad \text{ in the support of} \quad w_0.\]
In particular, $\mathcal{K}(x,z) = 0$ unless $|x''-z''|\le 8\lambda^{-1/2}$ and $|x'-z'|\le 8$. Isolating the block integral in the kernel, define
\[
G(y')=\int_{\mathbb{R}^d} e^{2\pi iP_{\rm blk}(y'')}w_0(y',y'')\,dy'' .
\]
Trivial estimation of the integral using the support restriction gives $|\partial_{y'}^{\alpha}G(y')| \lesssim_{\alpha} \lambda^{-d/2}$ for $\alpha \in \N_0^{k-1}$.  Applying Lemma~\ref{lem:free} (with $m=k-1$, $a = G$, $P = P_{\textrm{free}}$, $R=4$, $c_0=1/2$, $C_0=2$, $b_{-} = 1/4$, $b_{+} = 1$) gives
\[
\Big|\int_{\mathbb{R}^{k-1}} e^{2\pi iP_{\rm free}(y')}G(y')\,dy' \Big| \lesssim \lambda^{-d/2}\prod_{i<k}(1+\lambda|x_i-z_i|)^{-1/2}\,\mathbf 1_{\{\|x''-z''\|_{\infty} \lesssim \lambda^{-1/2}\}}\mathbf 1_{\{\|x'-z' \|_{\infty} \lesssim 1\}}.
\]
Integrating in the $\sigma, \tau$ variables, we get
\[
|\mathcal K[w_0](x,z)|\lesssim \lambda^2\,\lambda^{-d/2}\prod_{i<k}(1+\lambda|x_i-z_i|)^{-1/2}\,\mathbf 1_{\{\|x''-z''\|_{\infty} \lesssim \lambda^{-1/2}\}}\mathbf 1_{\{\|x'-z'\|_{\infty} \lesssim 1\}}.
\]
Keeping $x$ fixed, integrating $|\mathcal K[w_0](x,z)|$ in $z$ variable (or vice versa), we gain $\lambda^{-(k-1)/2}$ from the free coordinates and $\lambda^{-d/2}$ from the block coordinates. This gives us the required estimates \eqref{eq: kernel_est}.
\subsection*{Freezing a block variable and oscillatory integral estimates for the remaining parts}
Fix $j \geq 1$. For each $\chi_{j,m}$, we permute the block coordinates, and assume, without loss of generality, that $m=d$. For simplicity, put $ \theta = \theta_j$, $L = L_{j,d}$ and $a_x = a_x[\chi_{j,m}]$. The amplitude $a_x$ has the following properties, uniformly in $x$ and in the choice of the measurable function $\bldr$.
\begin{enumerate}
\item[(A1)] $\supp a_x \subseteq \{ |y'-x' | \lesssim 1, | y''-x''| \lesssim \theta \}$.
\item[(A2)] $c_d\theta\le|y_n-x_n|\le4\theta$ on $\supp a_x$, with $c_d=1/(4\sqrt d)$.
\item[(A3)] $|\partial_{y'}^{\alpha'}\partial_{y''}^{\alpha''}a_x(y)|\lesssim_{\alpha}\theta^{-|\alpha''|}$ for any $y \in \Rn$.
\end{enumerate}

Write $x=(\overline{x},h)$ with $\overline{x}=(x_1,\dots,x_{n-1})$. Fix the last coordinate $h$, and put $T_hf(\overline{x})=Lf(\overline{x},h)$. This operator maps $L^2(\R^n)\to L^2(\R^{n-1})$. The kernel of $T_hT_h^*$ is $\mathcal{K}[w](x,z)$ defined in \eqref{eq: kernal_dual} with $w = a_x \overline{a_{z}}$ and $x_n = z_n = h$; that way, it is more meaningful to denote the kernel as $\mathcal{K}[w](\overline{x},\overline{z};h)$. 
Let $\eta=\tau b(x)-\sigma b(z)$, and $v = x-z$. We will also be using the notation
\[
v = (v',v'') = (v',\tilde{v}'',0) \in \R^{k-1} \times \R^{n-k} \times \R.
\]
The multiple integrals in the integral expression for $\mathcal{K}[w](\overline{x},\overline{z};h)$ are estimated in the following way. We use integration-by-parts for the integration in the frozen variable, Lemma~\ref{lem:block} for the remaining \textit{block} integration and Lemma~\ref{lem:free} for \textit{free} integration.

\vspace{2mm}
\emph{Integrate-by-parts in the frozen coordinate.}
Isolate the $y_n$-integral in \eqref{eq: kernal_dual}. Since $x_n=z_n=h$, the phase in $y_n$ is $\eta\,(y_n-h)^2$. Writing $t=y_n-h$, we have  $|t|\in[c_d\theta,4\theta]$ on $\supp w$ by (A2). By a change of variables, the $y_n$-integral can be expressed as
\[
B(y',\tilde y'',\eta)=\int_\R e^{2\pi i\eta t^2}\,w(y',\tilde y'',h+t)\,dt, \qquad \tilde y'' = (y_k,\cdots, y_{n-1}).
\]
For every $N \in \N$ and $\alpha' \in \N_0^{k-1},\alpha'' \in \N_0^{d-1}$, we claim
\begin{equation}\label{eq:B}
|\partial_{y'}^{\alpha'}\partial_{\tilde y''}^{\alpha''}B(y',\tilde y'',\eta)|\ \lesssim_N\ \theta^{\,1-|\alpha''|}\,(1+\theta^2|\eta|)^{-N}.
\end{equation}
This is obtained by integrating by parts using the operator $D = (4\pi i\eta t)^{-1}\partial_t$. Since $|t|\ge c_d\theta$, we have $|\partial_t^m(1/t)|\lesssim\theta^{-1-m}$ for all $m\geq 0$. In view of (A3), we then have
\[
|\partial_{y'}^{\alpha'}\partial_{\tilde y''}^{\alpha''}(D^\intercal)^N w|\lesssim(\theta^2|\eta|)^{-N}\theta^{-|\alpha''|} .
\]
Integrating over $|t|\le4\theta$ gives the factor $\theta$, and combined with the trivial bound ($N=0$), we achieve \eqref{eq:B}.

\vspace{2mm}
\emph{Dealing with the block integration.} Fix $y'$ and let
\[
G(y')=\int_{\R^e}e^{2\pi iP^{\flat}_{\rm blk}(\tilde y'')}\,B(y',\tilde y'',\eta)\,d\tilde y'',\qquad P^{\flat}_{\rm blk}=\sum_{i=k}^{n-1}\big[\tau b(x)(y_i-x_i)^2-\sigma b(z)(y_i-z_i)^2\big].
\]
Observe that $G$ is supported in $y'\in z'+[-4,4]^{k-1}$. To estimate $G(y')$ (and more generally $\partial_1\cdots\partial_{k-1}G$, which is the same integral with $B$ replaced by $\partial_{1}\cdots\partial_{k-1}B$), we use Lemma~\ref{lem:block} with $e = n-k$, $b=b(x)$ and $c=b(z)$. By \eqref{eq:B}, the amplitude satisfies the hypothesis \eqref{eq:ampL} of the lemma with $A=\theta$. By (A1), we have $C_1 = O(1)$. Applying Lemma~\ref{lem:block}, with $V=\theta\lambda \|\tilde v'' \|_\infty$ and $M=L-2$ arbitrary,
\[
|\partial_1\cdots\partial_{k-1}G(y')|\lesssim\theta^{\,1+e}(1+\theta^2|\eta|)^{-2}(1+V)^{-M}=\theta^{d}(1+\theta^2|\eta|)^{-2}(1+V)^{-M}.
\]

\vspace{2mm}
\emph{The free variables.} The estimation can be now completed with a final application of Lemma~\ref{lem:free} with $m=k-1$, $P = P_{\rm free}$, $b_i = b_i(x)$, $c_i = b_i(z)$ and $a = G$. Combining with the previous estimates, this gives us
\[
\Big|\int_{\mathbb{R}^n} e^{2\pi i(P_{\textrm{free}}(y') + P_{\textrm{blk}}(y''))}w(y)\,dy\Big|\lesssim\theta^d(1+\theta^2|\eta|)^{-2}(1+V)^{-M}\prod_{i<k}(1+\lambda|v_i|)^{-1/2}.
\]

We now move on to the frequency integrals in \eqref{eq: kernal_dual}. For fixed $\tau$,
\[
\int_{\mathbb{R}} (1+\theta^2|\eta|)^{-2}d\sigma = \int_{\mathbb{R}} (1+\theta^2|\tau b(x)-\sigma b(z)|)^{-2}d\sigma \lesssim \theta^{-2}.
\]
Integrating over $\tau$ ($\lesssim\lambda$) yields, 
\begin{equation}\label{eq:Kfrozen}
|\mathcal K[w](\overline{x},\overline{z}; h)|\lesssim\lambda\,\theta^{d-2}\prod_{i<k}(1+\lambda|x_i - z_i|)^{-1/2}\ (1+\theta\lambda \|\tilde{x}'' - \tilde{z}'' \|_\infty)^{-M}\,\mathbf 1_{\{\| x' - z'\|_{\infty} \lesssim 1, \|\tilde{x}'' - \tilde{z}''\|_{\infty} \lesssim \theta\}} .
\end{equation}
For a fixed $\overline{x}$, integrating \eqref{eq:Kfrozen} in $\overline{z}$ gives
\[\int_{\R^{n-1}} |\mathcal K[w](\overline{x},\overline{z}; h)| \ud \overline{z} \lesssim\lambda\,\theta^{d-2}\,\lambda^{-\frac{k-1}2}(\theta\lambda)^{-(d-1)} = \lambda^{1-\frac{k-1}2-(n-k)}\theta^{-1}=\lambda^{-2\alpha(n,k)}\theta^{-1}. \]
A similar estimate holds for the $\overline{x}$ integral. By Schur's test, we conclude that
\[
\|Lf(\cdot,h)\|_{L^2(\R^{n-1})}^2 = \|T_hf\|_{L^2(\R^{n-1})}^2 \lesssim \lambda^{-2\alpha(n,k)}\theta^{-1}\big\|f \big\|_2^2 .
\]
It remains to integrate in $h$ now. By (A2), $T_hf = T_hf\mathbf 1_{\{|y_n-h|\le4\theta\}}$. Therefore,
\[
\|Lf(\cdot,h)\|_{L^2(\R^{n-1})}^2\lesssim\lambda^{-2\alpha(n,k)}\theta^{-1}\,\big\|f\mathbf 1_{\{|y_n-h|\le4\theta\}}\big\|_2^2 .
\]
By Fubini, $\int\|f\mathbf 1_{\{|y_n-h|\le4\theta\}}\|_2^2\,dh=8\theta\|f\|_2^2$, so
\[
\|Lf\|_{L^2(\Rn)}^2\lesssim\lambda^{-2\alpha(n,k)}\|f\|_{L^2(\Rn)}^2 .
\]
This proves \eqref{eq:fio_op_est}, uniformly in $j\ge1$, $m$ and the choice of radii.

\begin{remark}\label{rem: endpoints}
When $k = 1$ or $k = n$, the argument gets simplified. In particular, the dyadic decomposition in the block variables is no longer necessary. If $k = n$ $(d = 1)$, then the $n$-th coordinate becomes the only block variable. Since $|u| > 1/2$ in the support of $\chi$, by permuting the coordinates, we can safely assume that $|u_n| \sim 1$. Consequently, $L_0$ and $L_{j,1}$ are all trivial operators unless $j = J$. In the estimation of $L_{J,1}$, we use Lemma~\ref{lem:free} alone, as $n-k = 0$.

If $k = 1$ ($d = n$), all variables are block. In the support of $\chi$, we have $|u''| \sim 1$. As above, $L_0, L_{j,m}$ are trivial unless $j = J$ for any $1 \leq m \leq d$. Now, in the estimation of $L_{J,m}$, as there are no free parameters, we only use Lemma~\ref{lem:block}.
\end{remark}
\section{Proof of Block Lemma (Lemma~\ref{lem:block})}\label{sec: block lemma}

In this section we prove Lemma~\ref{lem:block}. Compared to Lemma~\ref{lem:free}, the key new ingredient is that in the block coordinates, the phase function shares the same two coefficients.

\begin{proof}[Proof of Lemma~\ref{lem:block}]
Let $i_*$ attain $\norm{v}_\infty=|v_{i_*}|$, and fix $0<\kappa \le 1/(16C_1)$. The analysis is divided into two cases.

\medskip
\noindent \emph{Case 1: $\theta|\eta|>\kappa\lambda|v_{i_*}|$.} Here, $\theta^2|\eta|>\kappa\theta\lambda|v_{i_*}|=\kappa V$. The trivial bound, with the support of volume $(2C_1\theta)^e$ and \eqref{eq:ampL} for $\alpha=0$, gives
\[
\Big|\int_{\R^e} e^{2\pi iQ(w)}a(w) \, \dw\Big|\lesssim A\theta^e(1+\theta^2|\eta|)^{-L}\le A\theta^e(1+\theta^2|\eta|)^{-2}(1+\kappa V)^{-(L-2)}.
\]

\medskip
\noindent \emph{Case 2: $\theta|\eta|\le\kappa\lambda|v_{i_*}|$.} Without loss of generality, let us assume that $i_*=1$. If $V<1$ the trivial bound suffices, so let $V\ge1$. Doing a change of variable $t=\theta^{-1}(w_{1} - z_{1})$, the $w_{1}$ integral can be expressed as
\begin{equation*}
I_{*} = \theta \int_{\mathbb{R}} e^{2\pi iP(t)}g(t) \, \dt,
\end{equation*}
where the amplitude
$g \in C_c^{\infty}(\R)$ is supported in $[-C_1,C_1]$ and
\begin{equation} \label{eq:amp rescaled}
|g^{(k)}(t)|\le A(1+\theta^2|\eta|)^{-L}\qquad \text{for} \quad t \in \R, k \geq 0.
\end{equation}
Note that $g(t)=a(\theta t+z_1,w_2\dots,w_e)$ keeping $w_2,\dots,w_e$ fixed.
The phase is given by 
\[P(t)=\tau b \theta^2 (t + \theta^{-1}(z_{1} - x_{1}))^2-\sigma c \theta^2t^2 = \eta \theta^2t^2 - 2 \tau b \theta t v_{1} + \tau b |v_{1}|^2,  \] with
\[
P'(t)=2 \eta \theta^2 t - 2\tau b \theta v_{1},\qquad P''(t) = 2\eta \theta^2 .
\]
On the support $|t|\le C_1$ and $|\tau b|\ge\lambda/8$, so
\[
|P'(t)|\ge\frac{\theta \lambda|v_{1}|}{4}-2|\eta|C_1\theta^2 \ge \theta \lambda |v_{1}|\Big(\frac14-2\kappa C_1\Big)\ge\frac{\theta \lambda |v_{1}|}{8}.
\]
Using the operator $\mathcal{L} = (2\pi iP')^{-1}\partial_t$, we carry out integration by parts. Since $P'$ is affine in $t$,
\[
|\partial_t^{m}(1/P')|=m!\,|P''|^m|P'|^{-m-1}\lesssim_m\Big(\frac{|\eta \theta|}{\lambda|v_{1}|}\Big)^{m}( \theta \lambda|v_{1}|)^{-1}\le\kappa^{m}( \theta \lambda|v_{1}|)^{-1},
\]
using $|\eta \theta|\le\kappa\lambda|v_{1}|$. By the chain rule and \eqref{eq:amp rescaled}, we obtain \[|\frac{d^m}{dt^m}(\mathcal{L}^\intercal g)(t)|\lesssim_{m} A(1+\theta^2|\eta|)^{-L}(\theta\lambda|v_{1}|)^{-1}= A(1+\theta^2|\eta|)^{-L}V^{-1} \]for any $m \geq 0$. Using induction, we establish the more general estimate 
\[|\frac{d^m}{dt^m}((\mathcal{L}^\intercal)^{N} g)(t)|\lesssim_{m,N}  A(1+\theta^2|\eta|)^{-L}V^{-N}, \qquad N \geq 1. \]
In particular, by acting $\mathcal{L}$ many times, we obtain
\[ |I_*| \lesssim_{L} A\theta (1+\theta^2|\eta|)^{-L} V^{-L}. \]
Integrating over the remaining variables (volume $\lesssim\theta^{e-1}$) gives
\[
\Big|\int_{\R^e} e^{2\pi iQ(w)}a(w) \, \dw \Big|\lesssim A\theta^e(1+\theta^2|\eta|)^{-L}V^{-L}\lesssim A\theta^e(1+\theta^2|\eta|)^{-2}(1+V)^{-L}.\qedhere
\]
\end{proof}


\section{Sharp example}\label{sec: sharp example}
In this section we construct a sharp example to prove the necessary condition in Theorem~\ref{thm: main}. The basic idea is based on a Knapp-type example which exploits the non-zero Gaussian curvature of the ellipsoid.  
When $k=n$, such an argument was used to prove the necessary condition in Theorem~\ref{thm: main} in \cite[Appendix A]{hickmanZahl_strongsph} and we adapt their argument to address the case $k \leq n$.
\begin{prop} 
\label{prop: sharp ex} 
  For $1 \leq p \leq p_{k,n}$, there exists $g \in L^p(\Rn)$ and a set $\Omega$ with $|\Omega| > 0$ such that 
  \[\mathcal{M}_{k,n} g(x) = \infty \qquad  \text{ for all} \quad x \in \Omega.\]
\end{prop}

\medskip
Before proving the proposition, we will prove some preliminary results. Define
\[E(x,\bldr):=\{y\in\R^n: F_{x,\bldr}(y)=0\} , \quad \text{where} \quad F_{x,\bldr}(y):=|\delta_{\bldr}^{-1}(x-y)|^2-1. \]
Consider the $(k-1)$-dimensional subspace
\[
  \mathcal W:=\{w\in\R^n:\ w_1+\dots+w_k=0,\ w_{k+1}=\dots=w_n=0\}.
\]
Let $a_1,\dots,a_{k-1}$ be an orthonormal basis of $\mathcal W$ (for example, $a_i=\frac{1}{\sqrt{i(i+1)}}(1,\dots,1,-i,0,\dots,0)$ with $-i$ at the $i+1$ co-ordinate). With $d=n-k+1$, take the vectors
\[
  b_1:=\tfrac1{\sqrt k}(\underbrace{1,\dots,1}_{k\text{ many}},0,\dots,0)\, \qquad \text{ and }\qquad b_m:=e_{k+m-1}\quad(2\le m\le d).
\]
Then $a_1,\dots,a_{k-1},b_1,\dots,b_d$ is an orthonormal basis of $\R^n$ and
$\mathcal W^\perp= \textrm{span}(b_1,\dots,b_d)$. It may be noted that
\begin{equation}\label{eq: v_orth_w}
    \nu\in\R^n \text{ is orthogonal to }\mathcal W \qquad \text{if and only if} \qquad \nu_1=\dots=\nu_k.
\end{equation}
Indeed, $\nu\perp\mathcal W$ means $\sum_{i\le k}\nu_iw_i=0$ for every $w\in\R^k$ with $\sum w_i=0$,
that is, $(\nu_1,\dots,\nu_k)$ is a multiple of $(1,\dots,1)$.

We introduce two quantities that measure the anisotropic size of a vector. For $y\in\R^n$ and $(s,t)\in\R^{k-1}\times\R^{n-k}$, let
\[
  \mu(y):=\sum_{i=1}^{k-1}\inn{y}{a_i}^2+\sum_{m=1}^{d}|\inn{y}{b_m}|,\quad \text{and} \quad
  \varrho(s,t):=|s|^2+|t| .
\]
Set $a:=\frac{2n-k-1}{2} = \frac{k-1}{2} + (n-k)$. For $\tau > 0$, scaling the components in the direction of $a_1, a_2,\cdots,a_{k-1}$ by $\tau^{1/2}$ and the remaining ones by $\tau$ gives
\[  |\{ y \in \R^n : \mu(y) \le\tau\}|=c_\mu\,\tau^{a+1},\qquad |\{(s,t) \in \R^{n-1}: \varrho(s,t) \le\tau\}|=c_\varrho\,\tau^{a},
\]
for some $0<c_\mu,c_\varrho<\infty$. Consequently, for every
measurable $G\ge 0$ and $\tau_1>0$,
\begin{equation}\label{eq:layer_cake}
  \int_{\{\mu<\tau_1\}}G(\mu(y))\,dy=(a+1)c_\mu\!\int_0^{\tau_1}G(\tau)\,\tau^{a}\,d\tau,\qquad
  \int_{\{\varrho<\tau_1\}}G(\varrho(s,t))\,ds\,dt=a\,c_\varrho\!\int_0^{\tau_1}G(\tau)\,\tau^{a-1}\,d\tau .
\end{equation}

The following lemma makes the parameter-counting rigorous. It shows that $\mathcal{W}$ can be placed inside the tangent plane (at the origin) of ellipsoids with generic centres.
\begin{lem}\label{lem: adm_centres}
There exists $\Omega\subseteq\R^n$ with $|\Omega|>0$ such that for all $x\in\Omega$, there exists $\bldr = \bldr (x) \in[1,2]^k$ with
\begin{enumerate}[label={\rm(\alph*)}]
\item $0\in E(x,\bldr)$,
\item $\nabla F_{x,\bldr}(0)$ is nonzero and orthogonal to $\mathcal W$.
\end{enumerate}
\end{lem}
\begin{proof}
Suppose $k \le n-1$. By \eqref{eq: v_orth_w}, we have $\nabla F_{x,r}(0)=-2\Big(\frac{x_1}{r_1^2},\frac{x_2}{r_2^2},\dots,\frac{x_k}{\rho^2}, \dots, \frac{x_n}{\rho^2}\Big)$ to be orthogonal to $\mathcal W$ if and only if 
$x_k = c\rho^2$, $x_j=cr_j^2$ for $1 \le j \le k -1$ for some choice of $c\in\R$. Moreover, in order for $0 \in E(x,\bldr)$, we must have
\[
\sum_{i=k+1}^nx_i^2=\rho^2- \rho^2c^2(\sum_{i=1}^{k-1}r_i^2 + \rho^2).
\]
Take the map $\Phi:\R^{k+1}\to\R^{k+1}$ defined as
\[
\Phi(r_1,r_2,\dots,\rho,c)=\Big(cr_1^2,\dots,c r_{k-1}^2, c\rho^2, \rho^2- \rho^2c^2(\sum_{i=1}^{k-1}r_i^2 + \rho^2)\Big).
\]
We need to make sure that $\Phi$ is locally invertible. Its determinant $\det D\Phi(r_1,r_2,\dots,\rho,c)$ equals
\[
\begin{vmatrix}
2cr_1 & 0 & 0 & \cdots & 0 & -\rho^2c^2\,2r_1\\
0 & 2cr_2 & 0 & \cdots & 0 & -\rho^2c^2\,2r_2\\
\vdots & & & & & \vdots\\
0 & 0 & \cdots & & 2c\rho & 2\rho\Big[1-c^2\Big(\sum r_i^2 + \rho^2\Big)\Big]-2c^2\rho^3\\
r_1^2 & r_2^2 & \cdots & \cdots & \rho^2 & -2c\rho^2\Big(\sum r_i^2 + \rho^2\Big)
\end{vmatrix}.
\]
Setting $r_i = \rho$ for all $i$, the determinant simplifies to
\begin{align*}
2^k\rho^{2+k}c^{k-1}
\begin{vmatrix}
1 & 0 & 0 & \cdots & 0 & -\rho^2c\\
0 & 1 & 0 & \cdots & 0 & -\rho^2c\\
\vdots & & & & & \vdots\\
0 & 0 & \cdots & & c & 1-c^2(k+1)\rho^2\\
1 & 1 & \cdots & \cdots & 1 & -2ck\rho^2
\end{vmatrix} = -2^k\rho^{2+k}c^{k-1},
\end{align*}
which is non-zero if $\rho,c\ne0$.
Therefore, $\Phi$ is locally invertible on an open set $\Omega_0$ around $\Phi(\tfrac{3}{2},\dots,\tfrac{3}{2},\tfrac{1}{2n})$. Find $\Omega_1 \overset{\text{open}}{\subseteq}\R^{k}$ and $I \overset{\text{open}}{\subseteq} (0,\infty)$ such that $\Omega_1\times I \subseteq\Omega_0$. Consider $\Omega=\Omega_1 \times A$, where $ A = \{x''\in\R^{n-k}:|x''|^2\in I\}$. Clearly, $|\Omega| > 0$ and $(a)$ and $(b)$ are immediate by construction.

The argument is similar when $k = n$. Here, we see that $\nabla F_{x,r}(0)$ is orthogonal to $\mathcal{W}$ if and only if $x_n = \rho^2 / |\bldr|$, $x_j = r_j^2 / |\bldr|$, for $1 \leq j \leq n-1$. As above, we investigate the invertibility of the function $\Psi: \R^n \rightarrow \R^n$ given by 
\[\Psi(r_1,\dots, r_{n-1}, \rho)  = \frac{1}{|\bldr|}(r_1^2, \dots,r_{n-1}^2,\rho^2).\]
Again, we can show that the determinant of $D \Psi$ is non-zero when $r_1,\cdots r_{n-1}, \rho > 0$. This gives an open set $\Omega$ around $\Psi(\tfrac{3}{2},\dots,\tfrac{3}{2})$ where $\Psi$ can be inverted, as desired.
\end{proof}
\begin{lem}\label{lem:graph}
Let $x\in\Omega$, $\bldr=\bldr(x)$ be as in Lemma~\ref{lem: adm_centres}. Set $E=E(x,\bldr)$, $\nu=\nabla F_{x,\bldr}(0)$ and $N=\nu/|\nu|$. By Lemma~\ref{lem: adm_centres}(b),
$\mathcal W\subset\nu^\perp$; let $c_1,\dots,c_{n-k}$ be an orthonormal basis of $\nu^\perp\cap\mathcal W^\perp$. Then there are $C_0\ge1$, $0<\epsilon<1$ and a smooth function $\phi$ such that, with
\[
  \Gamma(s,t):=\sum_{i=1}^{k-1}s_ia_i+\sum_{j=1}^{n-k}t_jc_j+\phi(s,t)N,\qquad
  U:=\{(s,t):\varrho(s,t)<\epsilon\},
\]
the following hold for $(s,t)\in U$:
\begin{enumerate}[label={\rm(\alph*)}]
 \item $\Gamma(s,t)\in E$, and $f \ast \sigma_{\bldr}(x) \gtrsim_n \int_U f(\Gamma(s,t))\,ds\,dt$ \quad for every measurable $f\ge0$.
 \item $\mu(\Gamma(s,t)){\le} C_0\,\varrho(s,t) < 1/2$.
\end{enumerate}
\end{lem}

\begin{proof}
The vectors $\{a_i,c_j :1\leq i\leq k-1, \, 1\leq j\leq n-k \}$ form an orthonormal basis of $\nu^\perp$ by the given condition in the statement of this lemma. Given any vector in $\R^n$, we can write it uniquely as a linear combination of $N$ and $\{a_i,c_j\}$. We know that when $(x,r(x))$ are as in Lemma~\ref{lem: adm_centres}, the function
$(s,t,\theta)\mapsto F_{x,r}(\sum s_ia_i+\sum t_jc_j+\theta N)$ vanishes at the origin, has $\theta$-derivative $|\nu|\ne0$ there and $\mathcal{W}$ is in the tangent space of $E(x,r)$ at the origin.

By the implicit function theorem, there are $\epsilon_1>0$ and a smooth $\phi$ on $B(0,\epsilon_1)\subset \R^{n-1}$ with $\phi(0)=0$ 
and $F_{x,r}(\Gamma(s,t))=0$ for $(s,t)\in B(0,\epsilon_1)$. Moreover $\nabla\phi(0)=0$, because the $\{a_i,c_j\}$ are orthogonal to $N$ and $\{\partial_{s_i}F_{x,r}(\Gamma(0,0)), \partial_{t_j}F_{x,r}(\Gamma(0,0)) : 1\leq i\leq k-1,1\leq j\leq n-k\}$ span the tangent space at $F_{x,r}(\Gamma(0,0))$. Therefore $|\phi(s,t)|\le \tilde{C}|(s,t)|^2$ near $0$.

Part $(a)$ follows from standard arguments. Define $U:=\{(s,t):\varrho(s,t)<\epsilon\}$. Choose $0<\epsilon<1$ small enough such that $U \subset B(0,\epsilon_1)$. Clearly $\Gamma (s,t)\in E$ for $(s,t)\in U$. Let $B(0,\delta)\subset\R^n$. When $y\in E_{x,r}\cap B(0,\delta)$ for $\delta$ small enough, we can write it uniquely as $y=\Gamma(s,t)$ for $(s,t)\in B(0,\epsilon_1)$ as shown above. We can also take $\delta=\epsilon_1$ here. When $(x,r(x))$ are as in Lemma~\ref{lem: adm_centres} and $f\geq 0$ measurable, we know that $f\ast \sigma_{\bldr}(x)\geq \int_{E_{x,r}\cap B(0,\delta)}f(y)d\sigma(y)$. 
On integration on a local patch of $E_{x,r}\cap B(0,\delta)$, we get the desired lower bound for $f\ast \sigma_{\bldr}(x)$. 

For part $(b)$, we make the following argument.
 By our choice of $\epsilon<1$ above, we have $|t|<1$ on $U$. 
Since $\{a_i,c_j,N\}$ is orthonormal, $\inn{\Gamma(s,t)}{a_i}=s_i$, hence $\sum_i\inn{\Gamma(s,t)}{a_i}^2=|s|^2$. Since $b_m\perp a_i$,
\[
  |\inn{\Gamma(s,t)}{b_m}|=\Big|\Big\langle\sum_j t_jc_j+\phi N,\,b_m\Big\rangle\Big|\le|t|+|\phi|
  \le|t|+\tilde{C}(|s|^2+|t|^2)\le(1+\tilde{C})\varrho(s,t),
\]
using $|t|<1$. Summing over $m$ gives $\mu(\Gamma(s,t))\le|s|^2+d(1+\tilde{C})\varrho(s,t) \le C_0\varrho(s,t)$ with $C_0:=1+d(1+\tilde{C})$. Given $C_0$, we can choose $\epsilon$ small enough such that $C_0\epsilon<1/2$.
\end{proof}

\subsection{Proof of Proposition~\ref{prop: sharp ex}}
Now we are ready to prove Proposition~\ref{prop: sharp ex}.
We will construct a compactly supported function $g$, so it suffices to take
$p=p_{k,n}$. Define
\[
  \Phi(\tau):=\frac{1}{\tau^{a} \log(1/\tau)} \quad \text{for $0<\tau<1/2$,}\qquad
g(y):=\begin{cases}\Phi(\mu(y)),&\mu(y)< 1/2,\\ 0,&\text{otherwise.}\end{cases}
\]
It is easy to check that $\Phi$ is a monotonically decreasing function. By \eqref{eq:layer_cake} and $ap=a+1$, we have
\[
  \int g^p\,dy=(a+1)c_\mu\int_0^{1/2}\tau^{-ap}\log^{-p}(1/\tau)\,\tau^{a}\,d\tau
  =(a+1)c_\mu\int_0^{1/2}\frac{d\tau}{\tau\,\log^{p}(1/\tau)}<\infty,
\]
because $p>1$.

Let $x\in\Omega$ and $\bldr=\bldr(x)$ be as in Lemma~\ref{lem: adm_centres}. Then by Lemma~\ref{lem:graph}(a),
\[
  \mm_{k,n} g(x)\ge g*\sigma_{\bldr}(x)\gtrsim_n \int_Ug(\Gamma(s,t))\,ds\,dt .
\]
By Lemma~\ref{lem:graph}(b) and the monotonicity of $\Phi$, $g(\Gamma(s,t))\ge \Phi(C_0\varrho(s,t))\ge C_0^{-a}\Phi(\varrho(s,t))$. By \eqref{eq:layer_cake} again,
\[
  \mm_{k,n} g(x)\ \gtrsim_n C_0^{-a}\,a\,c_\varrho\int_0^{1/(2C_0)}\Phi(\tau)\,\tau^{a-1}\,d\tau
  =C_0^{-a}\,a\,c_\varrho\int_0^{1/(2C_0)}\frac{d\tau}{\tau\log(1/\tau)}=\infty,
\]
completing the proof. \qed


\section{Local to Global estimates}
\label{Section: Local to global}

In this section we consider a generalised version of $\mm_{k,n}$ and show how the $L^2$ estimate for the global maximal function is implied by its local variant. We also obtain Lemma~\ref{lem: loc_to_glob} as a special case.

\begin{prop}\label{prop: local_to_global}
Let $m_1,\ldots,m_s \in \N$ and $n = \sum_{q = 1}^s m_q$. Let $\grp 1,\ldots, \grp s$ be a partition of $\{1,\ldots,n\}$ with $m_{q}=|\grp q|$. For $ \bldr=(r_1,\ldots,r_s)\in(0,\infty)^s$, define the grouped dilation
\[
D_{\bldr} x :=(r_{q}x_i)_{i\in \grp q,\,1\leq q\leq s},
\qquad \text{ for  $x = (x_i)_{1 \le i \le n}$}.
\]
For $K:\R^n\to\mathbb C$, define its normalized dilation by
\[
K_{\bldr}(x)= [\det D_{\bldr}]^{-1}K(D_{\bldr}^{-1}x).
\]
Assume that $K\in C_c^1(\R^n)$, $\supp K\subset[-2,2]^n$ and set $B := \Norm{K}_{C^1}$. Suppose that the local maximal operator satisfies
\begin{equation}\label{eq:local}
\Big\|\sup_{\bldr \in[1,2]^s}|K_{\bldr}*f|\Big\|_{L^2(\R^n)}\leq A\Norm{f}_{L^2(\R^n)}.
\end{equation}
Then, there exists $C$ (depending on $n,s$) such that
\begin{equation}\label{eq:global}
\Big\|\sup_{ \bldr \in(0,\infty)^s}|K_{\bldr}*f|\Big\|_{L^2(\R^n)}
\leq C\big( (\log {n} + M)^{s/2} A+2^{-M}B\big)
\Norm{f}_{L^2(\R^n)} 
\end{equation}
for every integer $M\geq3$.    
\end{prop}

\begin{remark}
For the $k$-parameter maximal function in which the first $k-1$ coordinates are dilated independently and the coordinates $k,\ldots,n$ share one dilation, take
\[
\grp q=\{q\}\quad(1\leq q \leq k-1),
\qquad \grp k=\{k,k+1,\ldots,n\}.
\]
Then $s=k$, and the factor $(\log {n} + M)^{s/2}$ in \eqref{eq:global} become $(\log {n} + M)^{k/2}$. Furthermore, by setting $K = K_{\lambda}$ as defined in Section~\ref{sec: freq localis}, we have $B \sim \lambda^2$. In this special case, we obtain Lemma~\ref{lem: loc_to_glob}.
\end{remark}

The special case of the proposition when $s = n$ (or, equivalently, $m_1= \cdots = m_s = 1$) is proved in \cite[Lemma 1.4]{chen_strong_max}. Given the special form of dilations in our maximal function, note that we cannot directly apply their result. However, we can adapt their proof to obtain Proposition~\ref{prop: local_to_global}.

\vspace{1em}
For $I \subseteq\{1,\ldots,s\}$, $n_I =\sum_{q\in I} m_q$ and $x_I = (x_i)_{i \in \mathfrak{g}_q, q \in I}$. Write $J = I^c$ and define
\[
K^I(x_I)=\int_{\R^{n\!_J}}K(x_I,x_J)\,dx_J.
\]
The following lemma records how the estimates \eqref{eq:local} associated to $K$ transfers to $K^I$. We skip the proof as it follows from the arguments in \cite[\S 5.1]{chen_strong_max}.
\begin{lem}\label{lem: marginals_good}
Let $K$ satisfies all the assumptions of Proposition \ref{prop: local_to_global}. For any $I$, we have $\supp K^I\subset[-2,2]^{n_I}$ and $ \Norm{K^I}_{C^1}\leq C_{n}B.$ If $I\neq\varnothing$, then
\begin{equation*} 
\Big\|\sup_{t_I\in[1,2]^I}|(K^I)_{t_I}*_{I}g \Big\|_{L^2(\R^{n_I})}
\leq A\Norm{g}_{L^2(\R^{n_I})}.
\end{equation*}
Here $*_{I}$ denotes convolution only in the coordinates belonging to the groups in $I$. Furthermore, when $I=\varnothing$, we have
\begin{equation}\label{eq:scalar-marginal}
\left|\int_{\R^n}K(x)\,dx\right|\leq A.
\end{equation}
\end{lem}

Proposition \ref{prop: local_to_global} is proved using mathematical induction with $s$ as the induction parameter. In the base case $s = 0$, the maximal function is considered as map $f \to |\int K ||f|$. Consequently, the base case trivially follows from \eqref{eq:scalar-marginal}. Assume that the proposition holds whenever the number of partitions is strictly less than $s$. Now consider a kernel $K$ satisfying the required assumptions of the proposition.

Let us carry out a decomposition of the frequency space. Fix an even function $\vartheta\in C_c^\infty(\R)$ satisfying $0\leq\vartheta\leq1$, $\vartheta(\xi)=1$ for $|\xi|\leq1$, $\supp\vartheta\subset[-2,2]$, and let $\phi=\check\vartheta$. Thus $\phi$ is a Schwartz function and $\int\phi=1$. For each $q$, define a function
\[\Phi^{q}(x_{(q)}) := \prod_{i\in \grp q}\phi(x_i), \qquad \text{ where $x_{(q)} = (x_i)_{i \in \grp q}.$}\]
For each $1 \le q \le s$ and $\ell = (\ell_1,\cdots,\ell_s) \in \Z^s$, define Fourier multiplier operators $H_{q,\ell}$ and $L_{q,\ell}$ by
\begin{align*} 
\widehat{H_{q,\ell}f}(\xi)
=\widehat{\Phi^{q}}(2^{\ell_q-M}\xi_{(q)})\widehat f(\xi),
\qquad
\widehat{L_{q,\ell}f}(\xi)
= \widehat{\Phi^{q}}(2^{\ell_q + M}\xi_{(q)}) \widehat f(\xi),
\end{align*}
where $\xi_{(q)} = (\xi_i)_{i \in \grp q}$. Define
\begin{align*} 
    P_{\ell} := \prod_{q = 1}^s(H_{q,\ell}-L_{q,\ell}), \quad L_{J,\ell} :=\prod_{ q \in J}L_{q,\ell}, \quad \text{and} \quad E_{\ell} := \left(I-\prod_{q = 1}^sH_{q,\ell}\right) \prod_{q = 1}^s(I-L_{q,\ell}).
\end{align*}
All these operators commute. Using the identity $H_{q,\ell} L_{q,\ell} = L_{q,\ell}$ and expanding products gives
\begin{equation}\label{eq:decomp}
I=\sum_{\varnothing\ne J\subseteq\{1,\ldots,s\}}
(-1)^{|J|+1}L_{J,\ell}+ P_{\ell}
+E_{\ell}.
\end{equation}
When $s = n$, $\Phi^{q}$ is  a function of one variable for any $q$. Consequently, in such a case, the frequency localisation is independent between variables. When $s \neq n$, we group the variables in $\mathfrak{g}_q$ together for each $q$ and the localisation is independent between groups. This is the key difference between our decomposition and that of \cite{chen_strong_max}.

In view of \eqref{eq:decomp}, we need to measure the contribution from the different regions to estimate the global maximal function.
\begin{lem} \label{lem: high_mid_low}
There exists $C$ (depending on $n, s$) such that
\begin{align}
    \Norm{ \sup_{\ell \in \Z^s} \sup_{\bldt \in [1,2]^s } |K_{2^{\ell}\bldt} \ast E_{\ell}f|}_{L^2(\R^n)}
 & \leq C2^{-M}B \Norm{f}_{L^2(\R^n)}, \ \text{ and } \label{eq: high max est} \\
\Norm{ \sup_{\ell \in \Z^s} \sup_{\bldt \in [1,2]^s } |K_{2^{\ell}\bldt} \ast P_{\ell}f|}_{L^2(\R^n)}
& \leq C (\log {n} + M)^{s/2} A \Norm{f}_{L^2(\R^n)}.  \label{eq: mid max est}
\end{align}
Furthermore, for any $\emptyset \neq J \subseteq \{1,\cdots, s \}$ we have
\begin{align}
\Norm{\sup_{\ell \in \Z^s} \sup_{\bldt \in [1,2]^s } |K_{2^{\ell}\bldt} \ast L_{J,\ell}f|}_{L^2(\R^n)}
& \leq C((\log n + M)^{(s-|J |)/2} A + 2^{-M}B)\Norm{f}_{L^2(\R^n)}  \label{eq:low max est}
\end{align}
\end{lem}
The above lemma, combined with \eqref{eq:decomp}, gives the required estimate \eqref{eq:global}. This closes the induction argument. Therefore, the proof of Proposition \ref{prop: local_to_global} for any $s \in \N$ is complete.

It remains to prove Lemma \ref{lem: high_mid_low}
now. The inequalities \eqref{eq: high max est}--\eqref{eq:low max est} are obtained by different considerations. But first, let us define a product kernel
\[ W_{\bldr} (y) =  \prod_{q = 1}^s \prod_{i \in \mathfrak{g}_q} r_q^{-1}(1 + |y_i/r_q|)^{-3}, \qquad \bldr \in (0,\infty)^{s}, \ y \in \R^n,\]
and record the easy consequence of the one-dimensional Hardy--Littlewood maximal theorem
\begin{align}\label{eq: HL_multi_para}
    \Big\|\sup_{\bldr \in (0,\infty)^{s}} |W_{\bldr} \ast f| \Big\|_{L^p(\Rn)} \lesssim_{n,p} \norm{f}_{L^p(\Rn)} \qquad \text{ for }1 < p \le \infty.
\end{align} 
This will be used for error estimation in the upcoming arguments.

\vspace{1mm}
\noindent \textbf{Dealing with the high-frequencies}. We prove \eqref{eq: high max est} here. The regularity of $K$ is what plays the important role here. Define $\Lambda(x) = \prod_{i = 1}^{n} \phi(x_i)$ and note that $\Lambda_{2^{\ell - M}}$ is the kernel of $\prod_{q = 1}^sH_{q,\ell}$, where $\ell - M$ represents the vector $(\ell_1 - M, \cdots, \ell_s - M)$. As $\int \Lambda = 1$, the mean value theorem gives 
\[|K_{2^{\ell}\bldt}(y) - K_{2^{\ell}\bldt} \ast \Lambda_{2^{\ell - M}}(y)| \lesssim_{n} 2^{-M}B W_{2^{\ell} \bldt}(y) \qquad y \in \R^n. \]
 See \cite[\S~5.3]{chen_strong_max} for details. Consequently,
\begin{equation*}
    |K_{2^{\ell}\bldt} \ast \left(I-\prod_{q = 1}^sH_{q,\ell}\right) f(x)| \lesssim_n 2^{-M}B (W_{2^{\ell}\bldt} \ast |f|)(x). 
\end{equation*}
Let us also note that  \[\prod_{q = 1}^s(I-L_{q,\ell}) = I + \sum_{\emptyset \neq J \subseteq \{1,\dots,s \}} (-1)^{|J|} L_{J,\ell}. \]
For $J \neq \emptyset$, let $\Psi_{J,\ell}$ be the kernel of $L_{J,\ell}$ so that $L_{J,\ell}f = \Psi_{J,\ell} \ast_{J} f$. Set $\Psi_{\emptyset, \ell}$ to be the delta function. Then, 
\begin{align*}
|(K_{2^{\ell}\bldt} \ast E_{\ell}f)(x)| 
    & \leq  \sum_{J \subseteq \{1,\dots,s \}} \Big|\Psi_{J,\ell} \ast_{J} K_{2^{\ell}\bldt} \ast (I-\prod_{q = 1}^sH_{q,\ell})f (x)  \Big| \\
    & \lesssim_n 2^{-M} B \sum_{J \subseteq \{1,\dots,s \}}  (|\Psi_{J,\ell}| \ast_{J}  W_{2^{\ell} \bldt} \ast |f|)(x).
\end{align*}
Note that $|\Psi_{J,\ell}|\lesssim_N\prod_{q\in J}\prod_{i\in g_q}2^{-(\ell_q+M)}(1+|x_i|2^{-\ell_q-M})^{-N}$. In the $J$-groups, the decay of $\Psi_{J,\ell}$ is at a larger scale than $W_{2^{\ell} \bldt}$. Consequently, $|\Psi_{J,\ell}| \ast_{J}  W_{2^{\ell} \bldt} \ast |f| \lesssim W_{\bldr} \ast |f|$ for some suitable choice of $\bldr$. Therefore, 
\begin{align*}
\Big\| \sup_{\ell \in \Z^s} \sup_{\bldt \in [1,2]^s } |K_{2^{\ell}\bldt} \ast E_{\ell}f|\Big\|_{L^2(\R^n)} \lesssim_n 2^{-M} B  \Big\|\sup_{\bldr \in (0,\infty)^{s}} W_{\bldr} \ast |f| \Big\|_{L^2(\Rn)}.
\end{align*}
Applying \eqref{eq: HL_multi_para}, we obtain \eqref{eq: high max est}.

\vspace{1mm}

\noindent \textbf{Estimating the middle-frequency part.}
We prove \eqref{eq: mid max est} here. Recall that the Fourier multiplier of $P_{\ell}$ is given by
\begin{align*}
    p_{\ell}(\xi) &= \prod_{q=1}^s \left[\widehat{\Phi^{q}}(2^{\ell_q-M}\xi_{(q)}) - \widehat{\Phi^{q}}(2^{\ell_q + M}\xi_{(q)}) \right].
\end{align*}
Considering the support properties of $\widehat{\Phi^{q}}$, we have
\begin{equation*} 
 2^{-M - \ell_q} \le |\xi_{(q)}| \le \sqrt{m_q} 2^{M+1-\ell_q} \quad \text{for } q = 1,\cdots,s   
\end{equation*}
in the support of $p_{\ell}$. Consequently, for a fixed $\xi$,  $p_{\ell}(\xi) \neq 0$ implies
\begin{align*}
    -\log |\xi_{(q)}| -M < \ell_q < -\log |\xi_{(q)}|+M+1 + \log \sqrt{m_q} .
\end{align*}
Therefore, $\# \{\ell \in \Z^s: p_{\ell}(\xi) \neq 0 \} \lesssim_s (\log n + M)^s$. Since $|p_\ell|\leq1$, Plancherel's theorem implies
\begin{align}
    \label{eq:overlap}
    \sum_{\ell\in\mathbb Z^s} \Norm{P_\ell f}_2^2 &\leq \int_{\mathbb{R}^n} \sum_{\ell\in\mathbb Z^s} |p_{\ell}(\xi)|^2 |\widehat{f}(\xi)|^2 \, d\xi \lesssim (\log n + M)^s\Norm{f}_2^2.
\end{align}

The local estimate \eqref{eq:local} remains valid on each dyadic rectangle of radii. More precisely, using the fact $(K_{2^\ell \bldt}* g)(D_{2^\ell} x)= (K_{\bldt}* g(D_{2^\ell} \cdot))(x)$ gives
\begin{equation}\label{eq:rescaled-local}
\Big\|\sup_{\bldt \in[1,2]^s}|K_{2^\ell \bldt}*g|\Big\|_2\leq A\Norm{g}_2
\qquad(\ell\in\mathbb Z^s).
\end{equation}
The embedding $\ell_2 \subset \ell^{\infty}$ and the estimates \eqref{eq:overlap}, \eqref{eq:rescaled-local} now yield
\begin{align*}
\Big\|\sup_{\ell\in\mathbb Z^s}\sup_{\bldt\in[1,2]^s}
|K_{2^\ell \bldt}*P_\ell f|\Big\|_2^2 &\leq\sum_\ell
\Big\|\sup_{\bldt\in[1,2]^s}|K_{2^\ell 
\bldt}*P_\ell f|\Big\|_2^2 \lesssim_s A^2 (\log {n} + M)^s\Norm{f}_2^2 .
\end{align*}
With this, we conclude the proof of \eqref{eq: mid max est}.

\vspace{1mm}

\noindent \textbf{Low-frequency estimation via the induction hypothesis.} We provide a proof of \eqref{eq:low max est} here. 

For each $J$, our goal is to make use of the smoothing by $\Psi_{J,\ell}$ in $J$-groups, and reduce the estimation of maximal function in \eqref{eq:low max est} to that of a maximal function with fewer number of convolving variable groups (specifically $s - |J|$ groups).

Write $I = J^c$, let $\bldt_I$ be the projection of $\bldt$ onto $[1,2]^{|I|}$, and set $K^{I}_{\bldr_I} = (K_{\bldr})^{I}$. Using the regularity of $\Psi_{J,\ell}$, one can show that\footnote{See \cite[\S~5.3]{chen_strong_max} for details when $s = n$. The general case easily extends from their argument.}
\begin{equation}\label{eq: red_to_marginals}
   |\Psi_{J, \ell} \ast_J K_{2^{\ell}\bldt}(x_J, x_I) - \Psi_{J, \ell}(x_J) K_{(2^{\ell}\bldt)_I}^{I}(x_I)| \lesssim 2^{-M} B \, W_{w(\ell)}(x_J,x_I), 
\end{equation}
where the vector $w(\ell) = (w_i)$ has coordinates \[w_i = \begin{cases}
    2^{\ell_q + M}, & i \in \mathfrak{g}_q, q \in J \\
    2^{\ell_q}, & i \in \mathfrak{g}_q, q \in I.
\end{cases} \]
Indeed, on the support of $K_{2^\ell t}$ one has $|z_J|\lesssim 2^{\ell_q}$ in the $J$-groups, while $\Psi_{J,\ell}$ varies at scale $2^{\ell_q+M}$.  The mean value theorem therefore gives the factor $2^{-M}$. 

As a consequence of \eqref{eq: red_to_marginals}, we see that the cost of replacing the kernel $\Psi_{J, \ell} \ast_J K_{2^{\ell}\bldt}(x_J, x_I)$ with $\Psi_{J, \ell}(x_J) K_{(2^{\ell}\bldt)_I}^{I}(x_I)$ in the maximal function of \eqref{eq:low max est} is an acceptable error of $2^{-M}B$ in the operator norm. Now,
$$|\Psi_{J,\ell}*_J(K^I_{(2^\ell \bldt)_I}*_If)|\le |\Psi_{J,\ell}|*_JH,\qquad \text{where} \quad H:=\sup_{\ell_I,t_I}|K^I_{(2^\ell t)_I}*_If|.$$
Applying \eqref{eq: HL_multi_para} to remove the convolution in the $J$-variables to $H$, we see that \eqref{eq:low max est} now follows from
\[\Big\|\sup_{\ell \in Z^{|I|}} \sup_{\bldt \in [1,2]^{|I|}} |K_{(2^{\ell}\bldt)_I}^{I} \ast_I f|\Big\|_{L^2(\R^n)}
\leq C((\log n + M)^{|I|/2} A + 2^{-M}B)\Norm{f}_{L^2(\R^n)}. \]
Note the number of convolving variable groups have been reduced to $|I| \leq s - 1$. By Lemma \ref{lem: marginals_good}, $K^I$ satisfies the assumptions of the proposition and we are in a good position to apply the induction hypothesis. An application of the induction hypothesis followed by Fubini completes the argument now.
\section*{Acknowledgments}
During the initial round of discussions, the first author was supported by the ANRF-National Postdoctoral Fellowship at the Indian Institute of Science Education and Research, Berhampur. The third author was supported by the institute post-doctoral fellowship, Indian Institute of Science Education and Research, Mohali.
\section*{AI statement}
The mathematical ideas and arguments in this paper are the authors' own. The AI assistant Claude was used to help with the exposition, LaTeX formatting, and proofreading of the manuscript. The authors checked all mathematical statements and proofs and take full responsibility for the content. 
\bibliographystyle{plain}
\bibliography{references}
\end{document}